\pdfoutput=1
\documentclass[runningheads,envcountsame]{llncs}
\usepackage[T1]{fontenc}
\usepackage{newtxtext}
\usepackage{amsmath,amssymb}
\usepackage[varvw]{newtxmath}
\usepackage{booktabs,array}
\usepackage{xcolor}
\usepackage{tikz}
\usepackage{algorithm}
\usepackage[noend]{algpseudocode}
\usepackage{enumitem}

\setlist{itemsep=2pt,topsep=4pt}
\newcommand{\lo}{\smash[b]{\underline{y}}}
\newcommand{\up}{\overline{y}}
\newcommand{\minact}{\underline{\alpha}}
\newcommand{\maxact}{\overline{\alpha}}

\usepackage{hyperref}

\hypersetup{hidelinks}

\title{Projection View of Probing in MIP: A Computational Study}
\titlerunning{Projection View of Probing in MIP}
\author{Liding Xu\inst{1}\orcidID{0000-0002-0286-1109} \and Dominik Kamp\inst{1}\orcidID{0009-0005-5577-9992} \and Gioni Mexi\inst{1}\orcidID{0000-0003-0964-9802}}
\authorrunning{L. Xu et al.}
\institute{Zuse Institute Berlin, Berlin, Germany\\
\email{\{liding.xu,kamp,mexi\}@zib.de}}

\begin{document}
\maketitle

\begin{abstract}
Probing is an important presolving technique in mixed-integer programming: it tentatively fixes a binary variable to each of its values, propagates each fixing iteratively, and considers the resulting bounds to deduce variable fixings, unconditional bound tightenings, aggregations, and implications.
However, standard probing is computationally expensive, as it requires two full domain propagations per probed binary variable.
We introduce a projection view in which every probing deduction on a variable pair follows from two intervals enclosing the projection of the feasible set onto that pair.
While standard probing computes such intervals by propagating each fixing iteratively across all variables, any enclosing intervals give valid deductions.
At the single-constraint extreme of this projection view, we propose light probing: a fast method computing closed-form projections of individual linear constraints onto pairs of a binary anchor and a partner variable.
We enhance light probing with an impact threshold, whose prefix property guides the anchor selection, a lock-based pair score, and publication filters.
Implemented in SCIP and evaluated on a MIP benchmark, light probing alone recovers part of the benefit of standard probing at a small share of presolving time.
Added to standard probing, it finds a share of the fixings and aggregations first while the total reductions of all presolvers barely change, so that standard probing stops earlier.
On the instance-seed pairs solved by both compared configurations, light probing alone saves 4.7\% solving time, and on top of SCIP's default standard probing it saves 3.1\%.
This research also motivated a restriction of probing that now applies in SCIP by default.

\end{abstract}

\section{Introduction}\label{sec:intro}

Presolving transforms a mixed-integer program (MIP) into an equivalent formulation that is easier to solve, for example with fewer variables and constraints or a tighter linear relaxation, and it is among the most effective components of modern MIP solvers~\cite{achterberg2020presolve,achterberg2013mixed,gamrath2015progress}.
One important presolving technique is \emph{probing}~\cite{achterberg2007constraint,savelsbergh1994preprocessing}.
Probing selects a binary variable~$x$, tentatively fixes it to $0$ and to $1$, and applies domain propagation to each bound change implied by these iteratively.
Considering the bounds of another variable~$y$ after both propagations yields four types of deductions: a fixing of $x$ if one propagated range is empty, a tightening of the unconditional bounds of~$y$ if both propagated bounds were tightened on the same side, an aggregation of $y$ as a linear expression in~$x$ if both propagated ranges are fixing, and implications from $x$ to $y$ for any propagated bound tightening (Section~\ref{sec:fibers}).
Every probe applies full domain propagation~\cite{achterberg2007constraint,fugenschuh2005computational,savelsbergh1994preprocessing}, so probing all binary variables is expensive for real-world problems.
Solvers therefore rank the binary variables by a score and stop after a work limit or a series of probes without deductions~\cite{achterberg2007constraint,achterberg2020presolve,hojny2025scipoptimizationsuite100}, so that usually most of the binary variables are never considered for probing.
Recent work has enlarged the unit of probing to cliques~\cite{vonholly2025clique} and to pairs of binary variables~\cite{dai2026twocolumn}.

This paper pursues the complementary direction: these methods are constraint-based, as they propagate to all variables contained in a shared constraint, whereas we make probing \emph{variable-based} and ask how much of probing can be obtained by propagating each fixing only to one partner variable within single constraints instead of applying full domain propagation.
Each probing reduction is derived from implications, that is, bound tightenings of a variable~$y$ conditioned on the value of~$x$.
\emph{Light probing} propagates the fixing of $x$ only to $y$, separately in each linear constraint containing both variables, and intersects the resulting conditional intervals for $y$ into a valid outer approximation of the true projection.
It is weaker than probing with full domain propagation across all variables for any single binary variable, but it avoids iterative domain propagation and serves as an efficient presolving step before standard probing.

\paragraph{Contributions.}
We describe probing through a projection view in which every deduction on a variable pair follows from two intervals enclosing the projection of the feasible set onto that pair; any valid enclosing intervals guarantee correct deductions, and standard probing computes them by propagating each fixing iteratively across all variables (Section~\ref{sec:fibers}).
At the single-constraint extreme of this view, we propose light probing, which computes valid intervals in closed form, by a single propagation step on each constraint with the anchor fixed, and tightens them by intersecting them over all constraints containing the pair (Section~\ref{sec:row}).
We provide a complete presolving algorithm: we prove an impact threshold condition and a prefix property for anchors sorted by coefficient magnitude (Section~\ref{sec:scanrows}); we rank pairs by a lock-based score to prioritize productive deductions (Section~\ref{sec:deduction}); and we devise publication filters to avoid storing redundant relations (Section~\ref{sec:filters}).
Finally, we describe the implementation of light probing in SCIP (Section~\ref{sec:scan}), evaluate it on a benchmark test set and report a restriction of probing, motivated by this evaluation, that now applies in SCIP by default (Section~\ref{sec:experiments}).

\section{Related Work}
We review four lines of work that are related to light probing.

\emph{Single-constraint presolving and domain propagation.}
Activity-based bound tightening on single constraints goes back to Brearley, Mitra and Williams~\cite{brearley1975analysis} and is standard in LP and MIP presolving~\cite{achterberg2020presolve,andersen1995presolving,gamrath2015progress}.
Applied iteratively, it becomes domain propagation~\cite{achterberg2007constraint,fugenschuh2005computational,savelsbergh1994preprocessing}.
PaPILO provides an open-source parallel implementation of these and many other presolving reductions, including its own probing and simple probing~\cite{gleixner2023papilo}.
When SCIP is built with PaPILO, a dedicated presolver plugin calls PaPILO; independently, SCIP applies domain propagation through the propagation callbacks of its constraint handlers and has a separate probing plugin implemented as propagator~\cite{bolusani2024scip}.

\emph{Implications and cliques.}
A \emph{literal} is a binary variable $x$ or its negation $1-x$; we write $x^v$ for the literal that is true when $x=v$. A \emph{clique} is a set of literals of which at most one can be true; a clique of two literals is called a \emph{conflict}.
Atamt\"urk, Nemhauser and Savelsbergh~\cite{atamturk2000conflict} collect conflicts in the conflict graph, a vertex packing relaxation of the MIP~\cite{nemhauser1975vertex}, and use it for presolving and separation.
An \emph{implication} $x=v\Rightarrow y\le b$ (or $y\ge b$) relates a binary variable~$x$ to a bound tightening of another variable~$y$; if $y$ is binary, it is a conflict.
SCIP keeps conflicts in its clique table and other implications in its implication graph~\cite{achterberg2007constraint}, and uses both for propagation, cutting planes, conflict analysis~\cite{achterberg2007conflict} and the ordering of probing candidates.

\emph{Probing.}
Probing is a standard component of MIP solvers introduced by Savelsbergh~\cite{savelsbergh1994preprocessing}.
Variable selection and termination criteria are crucial for its effectivity, see~\cite{vonholly2025clique}.
SCIP ranks binary variables by a score based on their locks, implications and cliques, and terminates probing after a sequence of probes without deductions~\cite{achterberg2007constraint,bolusani2024scip}; we state the score in Section~\ref{sec:deduction}.
Clique probing~\cite{vonholly2025clique} probes the $k+1$ assignments of a clique of size $k$ instead of the $2k$ individual fixings of its members and speeds up SCIP by about 3\% on MIPLIB~2017 instances with cliques.
Two-column probing~\cite{dai2026twocolumn} probes the four assignments of a pair of binary variables that share a constraint and finds conflicts, fixings and equivalences that one-column probing misses.

\emph{Simple probing.}
Simple probing on a single equation~\cite{achterberg2020presolve} detects an equation in which one binary variable determines the values of all other variables, and aggregates them as linear functions of the binary variable without computing each propagated bound individually.
PaPILO implements it as a separate presolver~\cite{gleixner2023papilo}.

\section{Projection View on Probing Deductions}\label{sec:fibers}

We first visualize the deductions by standard probing.
Consider a MIP with linear relaxation $P=\{z\in\mathbb{R}^N:\ L\le Az\le U,\ \ell\le z\le u\}$ and feasible set $S=\{z\in P:\ z_k\in\mathbb{Z}\text{ for }k\in I\}$. Probing detects implications between two variables: a binary \emph{anchor} variable $x=z_i$ and a \emph{partner} variable $y=z_j$.
For $X\subseteq\mathbb{R}^N$, let $\Gamma^{ij}(X)=\{(z_i,z_j): z\in X\}\subseteq\mathbb{R}^2$ denote its projection onto $(x,y)$, and let $F^{ij}_v(X) = \{\,y\in\mathbb{R} : (v,y)\in\Gamma^{ij}(X)\,\}$, $v\in\{0,1\}$, denote its \emph{fiber} at $x=v$.

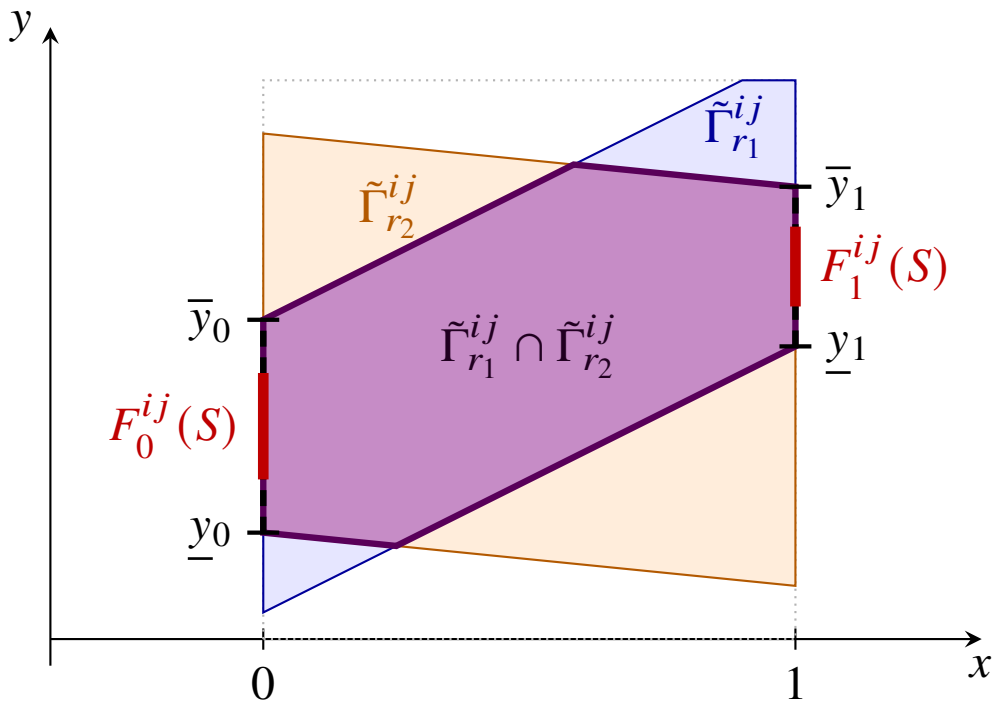
\begin{figure}[t]
\centering
\begin{tikzpicture}[scale=0.88,>=stealth]
  \draw[->] (-1.6,0) -- (5.4,0) node[below] {$x$};
  \draw[->] (-1.6,-0.2) -- (-1.6,4.6) node[left] {$y$};
  \foreach \px/\lab in {0/0,4/1} {
    \draw (\px,0.08) -- (\px,-0.08) node[below] {$\lab$};
  }
  \draw[gray!60,densely dotted] (0,0) rectangle (4,4.2);
  \def\rone{(0,0.2) -- (4,2.2) -- (4,4.2) -- (3.6,4.2) -- (0,2.4) -- cycle}
  \def\rtwo{(0,0.8) -- (4,0.4) -- (4,3.4) -- (0,3.8) -- cycle}
  \fill[blue!10] \rone;
  \fill[orange!14] \rtwo;
  \draw[blue!60!black] \rone;
  \draw[orange!70!black] \rtwo;
  \filldraw[fill=violet!45,draw=violet!70!black,very thick] (0,0.8) -- (1,0.7) -- (4,2.2) -- (4,3.4) -- (2.3333,3.5667) -- (0,2.4) -- cycle;
  \node[blue!60!black] at (3.55,3.85) {\small $\tilde\Gamma^{ij}_{r_1}$};
  \node[orange!70!black] at (0.95,3.25) {\small $\tilde\Gamma^{ij}_{r_2}$};
  \node[violet!25!black] at (2.0,2.2) {\small $\tilde\Gamma^{ij}_{r_1}\cap\tilde\Gamma^{ij}_{r_2}$};
  \draw[very thick,densely dashed,black] (0,0.8) -- (0,2.4);
  \draw[thick,black] (-0.12,0.8) -- (0.12,0.8) (-0.12,2.4) -- (0.12,2.4);
  \node[left] at (-0.1,0.8) {\small $\lo_0$};
  \node[left] at (-0.1,2.4) {\small $\up_0$};
  \draw[very thick,densely dashed,black] (4,2.2) -- (4,3.4);
  \draw[thick,black] (3.88,2.2) -- (4.12,2.2) (3.88,3.4) -- (4.12,3.4);
  \node[right] at (4.1,2.2) {\small $\lo_1$};
  \node[right] at (4.1,3.4) {\small $\up_1$};
  \draw[line width=2pt,red!75!black] (0,1.2) -- (0,2.0);
  \draw[line width=2pt,red!75!black] (4,2.5) -- (4,3.1);
  \node[left,red!75!black] at (-0.05,1.6) {\small $F^{ij}_0(S)$};
  \node[right,red!75!black] at (4.05,2.8) {\small $F^{ij}_1(S)$};
\end{tikzpicture}
\caption{Projections $\tilde\Gamma^{ij}_{r_1}$ and $\tilde\Gamma^{ij}_{r_2}$ of two single constraints onto $(x,y)$ within the box and their intersection (dark). The fibers of this intersection at $x=0$ and $x=1$ are valid intervals $[\lo_v,\up_v]$ (dashed), which enclose the fibers $F^{ij}_v(S)$ of the feasible set (solid) and thus guarantee valid deductions (Lemma~\ref{thm:valid}).}\label{fig:fibers}
\end{figure}

In general, intervals $[\lo_v,\up_v]$ are called \emph{valid} if they enclose the feasible partner values:
\begin{equation}\label{eq:condbounds}
  F^{ij}_v(S)\subseteq[\lo_v,\up_v],\qquad v\in\{0,1\}.
\end{equation}

Figure~\ref{fig:fibers} illustrates such intervals: light probing intersects the fibers of single-constraint projections (Section~\ref{sec:row}), which enclose the fibers of~$S$, and any wider intervals remain valid.

From any valid intervals, four standard presolving reductions can be derived, after rounding $\lo_v$ up and $\up_v$ down if $y$ is integral:
\begin{enumerate}[label=(D\arabic*),ref=(D\arabic*)]
  \item\label{red:D1} \emph{Fixing:} if $\lo_v>\up_v$, then $x$ is fixed to $1-v$; if this holds for both $v$, the problem is infeasible;
  \item\label{red:D2} \emph{Bound tightening:} the unconditional bounds of $y$ are tightened to $[\min \lo_v,\allowbreak \max \up_v]$ over all $v$ with $\lo_v\le\up_v$, if this interval is strictly contained in $[\ell_y,u_y]$;
  \item\label{red:D3} \emph{Aggregation:} if $\lo_v=\up_v=c_v$ for $v\in\{0,1\}$, then $y$ is aggregated as $y=c_0+(c_1-c_0)\,x$;
  \item\label{red:D4} \emph{Implication:} conditional bounds $x=v\Rightarrow \lo_v\le y\le\up_v$ are recorded as is.
\end{enumerate}

\begin{lemma}\label{thm:valid}
If the intervals $[\lo_v,\up_v]$, $v\in\{0,1\}$, are valid, then every feasible solution $z\in S$ satisfies reductions \ref{red:D1}--\ref{red:D4}.
\end{lemma}
\begin{proof}
Let $z\in S$ and $v=z_i$.
By~\eqref{eq:condbounds}, $z_j\in[\lo_v,\up_v]$.
Thus the interval at $v$ cannot be empty \ref{red:D1}, $z_j$ lies within the convex hull of both intervals \ref{red:D2}, evaluates to $c_0+(c_1-c_0)v$ when both intervals are singletons \ref{red:D3}, and satisfies the recorded implications \ref{red:D4}.\qed
\end{proof}

\section{Single Constraint Probing}\label{sec:row}

Consider a linear constraint $r$ of the form $L\le\sum_k a_kz_k\le U$ containing an anchor $x=z_i$ and partner $y=z_j$ with non-zero coefficients $a_i,a_j\ne 0$.
The inequalities $\sum_k a_kz_k\le U$ and $\sum_k a_kz_k\ge L$ are the two \emph{sides} of the constraint; a side with an infinite bound ($U=+\infty$ or $L=-\infty$) is omitted.
Let $\underline{c}_k=\min\{a_kz_k:\ell_k\le z_k\le u_k\}$ and $\overline{c}_k=\max\{a_kz_k:\ell_k\le z_k\le u_k\}$ denote the smallest and largest contributions of each term $a_kz_k$ to the \emph{activity}, the value of the left-hand side $\sum_k a_kz_k$, and let $d_k=\overline{c}_k-\underline{c}_k=|a_k|(u_k-\ell_k)$ be its \emph{impact}.
Over the box $[\ell,u]$, the total activity bounds are $\minact=\sum_k\underline{c}_k$ and $\maxact=\sum_k\overline{c}_k$, and the \emph{slacks} of the two sides are $C_U=U-\minact$ and $C_L=\maxact-L$.
For any pair $(x,y)=(z_i,z_j)$, the residual activity bounds of the remaining variables are
\begin{equation}\label{eq:residualact}
  \minact^*_{-ij}=\minact-\underline{c}_i-\underline{c}_j, \qquad \maxact^*_{-ij}=\maxact-\overline{c}_i-\overline{c}_j.
\end{equation}

\begin{definition}[Single-constraint projection]\label{def:pseudo}
The \emph{single-constraint projection} of constraint $r$ onto $(x,y)$ is
\begin{equation}\label{eq:pseudoproj}
  \tilde\Gamma^{ij}_r=\{(x,y)\in[\ell_x,u_x]\times[\ell_y,u_y]:\ L-\maxact^*_{-ij}\le a_ix+a_jy\le U-\minact^*_{-ij}\}.
\end{equation}
Equivalently, expressed in terms of the slacks, the two sides of $\tilde\Gamma^{ij}_r$ are
\begin{equation}\label{eq:slackproj}
  (a_ix-\underline{c}_i)+(a_jy-\underline{c}_j)\le C_U \quad\text{and}\quad (\overline{c}_i-a_ix)+(\overline{c}_j-a_jy)\le C_L.
\end{equation}
\end{definition}

Fixing the anchor $x$ to $v\in\{0,1\}$ in this projected constraint and solving for the partner is activity-based bound tightening of~$y$~\cite{brearley1975analysis}:
\begin{equation}\label{eq:rowfiber}
  L - a_iv - \maxact^*_{-ij} \;\le\; a_j y \;\le\; U - a_iv - \minact^*_{-ij}.
\end{equation}
Dividing by $a_j$ and intersecting with $[\ell_y,u_y]$ yields the conditional interval $[\lo^r_v,\up^r_v]$ for constraint $r$ in \emph{closed form}, that is, by a single propagation step on $r$ with the anchor fixed:
\begin{align}\label{eq:closedform}
  \lo^r_v &= \max\left\{\ell_y,\; \begin{cases} \frac{L - a_iv - \maxact^*_{-ij}}{a_j} & \text{if } a_j > 0, \\[4pt] \frac{U - a_iv - \minact^*_{-ij}}{a_j} & \text{if } a_j < 0, \end{cases}\right\}, \nonumber\\[4pt]
  \up^r_v &= \min\left\{u_y,\; \begin{cases} \frac{U - a_iv - \minact^*_{-ij}}{a_j} & \text{if } a_j > 0, \\[4pt] \frac{L - a_iv - \maxact^*_{-ij}}{a_j} & \text{if } a_j < 0. \end{cases}\right\}.
\end{align}
If $y$ is integral, the endpoints are rounded inwards to $\lceil\lo^r_v\rceil$ and $\lfloor\up^r_v\rfloor$.

Light probing then intersects these closed-form intervals across all constraints $R$ containing the pair $(x,y)$:
\[
  \lo_v=\max_{r\in R}\lo^r_v,\qquad \up_v=\min_{r\in R}\up^r_v.
\]
Because each $[\lo^r_v,\up^r_v]$ is valid for all feasible solutions in $S$ with $x=v$, their intersection $[\lo_v,\up_v]$ satisfies~\eqref{eq:condbounds} and certifies valid deductions \ref{red:D1}--\ref{red:D4} by Lemma~\ref{thm:valid}.

\begin{example}\label{ex:projection}
Let $x$ be binary, $y\in[0,10]$ integer and $w\in[0,2]$ continuous, and consider the constraints
\[
  r_1:\ y+4x+w\le 8, \qquad r_2:\ y-3x+w\ge 4.
\]
For $r_1$, the residual activity of $w$ is at least $0$, so~\eqref{eq:closedform} gives $\up^{r_1}_v=\min\{10,\,8-4v\}$, that is, $[\lo^{r_1}_0,\up^{r_1}_0]=[0,8]$ and $[\lo^{r_1}_1,\up^{r_1}_1]=[0,4]$.
For $r_2$, the residual activity of $w$ is at most $2$, so $\lo^{r_2}_v=\max\{0,\,4+3v-2\}$, that is, $[\lo^{r_2}_0,\up^{r_2}_0]=[2,10]$ and $[\lo^{r_2}_1,\up^{r_2}_1]=[5,10]$.
Each constraint alone leaves both intervals nonempty; $r_1$ alone would only certify the implication $x=1\Rightarrow y\le4$~\ref{red:D4}.
Their intersection gives $[\lo_0,\up_0]=[2,8]$ and $[\lo_1,\up_1]=[5,4]=\emptyset$.
Hence $x$ is fixed to $0$~\ref{red:D1}, and the bounds of $y$ are tightened to $[2,8]$~\ref{red:D2}.
Domain propagation cannot fix $x$, as $r_1$ and $r_2$ only imply $4x\le 8$ and $-3x\ge -8$; standard probing tentatively sets $x=1$ and propagates it through both constraints: $r_1$ reduces to $y+w\le 4$ and yields $y\le 4$, $r_2$ reduces to $y+w\ge 7$ and yields $y\ge 5$, so the domain of $y$ becomes empty, $x=1$ is infeasible, and $x$ is fixed to $0$.
Light probing certifies the same fixing without computing each propagated bound individually, by intersecting the closed-form intervals $[0,4]$ of $r_1$ and $[5,10]$ of $r_2$ for $x=1$.
\end{example}

\section{The Light Probing Algorithm}\label{sec:scan}

This section describes how light probing proceeds within a presolving round. Light probing runs with medium timing, so in every round it runs before standard probing, which has exhaustive timing.
It runs again only if the model changed since its preceding call, by fixings, aggregations, variable type, bound or hole changes, or added, deleted, upgraded or modified constraints, or if the numbers of stored implications or cliques changed since its last scan.
Each round consists of two phases.
In the \emph{scan} phase, every constraint of the linear constraint handler is visited once, and for selected anchor--partner pairs the conditional intervals~\eqref{eq:closedform} are computed for both values of the anchor; intervals obtained from different constraints for the same pair are intersected in a \emph{pair store}.
The pair store holds at most $\min\{N_{\max},\max\{10\,000,\rho n\}\}$ pairs, where $n$ is the number of active variables and $N_{\max}$ and $\rho$ are parameters (Table~\ref{tab:params}).
Once the store is full, the scan continues to intersect intervals for stored pairs and refuses new pairs.
The next scan starts at the first constraint with a refused pair, or one constraint later if the current scan started there, giving later constraints a chance to contribute new pairs; if no pair was refused, it starts at the front again.
In the \emph{deduction} phase, the stored pairs are visited, and reductions are derived from their intersected bounds by \ref{red:D1}--\ref{red:D4}.
Algorithm~\ref{alg:pprp} summarizes one round, where $\tau_1$ and $\tau_2$ are the termination limits of Section~\ref{sec:deduction}.
There, the \emph{relations} of a literal $x^v$ are the implications and cliques of $x^v$ stored in SCIP, a \emph{state} of a pair of binary variables is one of its four value combinations $(v,w)$, and a \emph{staged} aggregation is applied only after the deduction phase, so that the stored intervals stay valid while the pairs are read.
Section~\ref{sec:scanrows} analyzes which constraints and anchors can contribute using impact thresholds and the prefix property, Section~\ref{sec:deduction} describes the pair scoring and deduction ordering, and Section~\ref{sec:filters} presents the filters that bound the number of published relations.

\begin{algorithm}[t]
\caption{One round of light probing}\label{alg:pprp}
\begin{algorithmic}[1]
\Statex \textbf{Scan}
\For{each linear constraint $r$}
  \State compute the activity bounds $\minact,\maxact$ and the impacts $d_k$ of constraint $r$
  \State $\mathcal{A}\gets$ the $K$ binary variables of $r$ with the largest $|a_i|$ \Comment{Corollary~\ref{cor:prefix}}
  \If{the constraint filter applies} \textbf{continue} \Comment{Section~\ref{sec:scanrows}}\EndIf
  \For{each anchor $x=z_i\in\mathcal{A}$ and each value $v\in\{0,1\}$}
    \State compute the residual activity bounds, strengthened by the relations of $x^v$
    \For{each partner $y=z_j$ of $r$, $j\ne i$} \Comment{Section~\ref{sec:scanrows}}
      \State compute $[\lo^r_v,\up^r_v]$ by~\eqref{eq:closedform}; if it restricts the pair, intersect it into the entry of $(x,y)$
    \EndFor
  \EndFor
\EndFor
\Statex \textbf{Deduction}
\For{each stored pair $(x,y)$ in descending order of its score}
  \State intersect $[\lo_v,\up_v]$ with $[\ell_y,u_y]$ and with known implications on $(x,y)$, for $v\in\{0,1\}$
  \If{$\lo_0>\up_0$ and $\lo_1>\up_1$} \Return infeasible \EndIf
  \If{$\lo_v>\up_v$ for one $v$} fix $x\gets1-v$ \Comment{\ref{red:D1}}
  \ElsIf{$y$ is binary} derive the strongest of \ref{red:D1}--\ref{red:D4} for the surviving states
  \Else
    \State tighten the bounds of $y$ to $[\min_v\lo_v,\max_v\up_v]$ \Comment{\ref{red:D2}}
    \If{$\lo_v=\up_v=c_v$ for $v\in\{0,1\}$} stage $y=c_0+(c_1-c_0)\,x$ \Comment{\ref{red:D3}}
    \Else{} publish the implications $x=v\Rightarrow\lo_v\le y\le\up_v$ that pass the filters \Comment{\ref{red:D4}}
    \EndIf
  \EndIf
  \If{$\tau_1$ pairs in a row gave no fixing or aggregation, or $\tau_2$ no reduction} \textbf{break} \EndIf
\EndFor
\State merge the staged binary equalities into components; an odd complement cycle is infeasible
\State apply the staged aggregations
\end{algorithmic}
\end{algorithm}

\subsection{Prefiltering of Variable Pairs in Constraints}\label{sec:scanrows}

A constraint restricts a pair $(x,y)$ only if the two variables can jointly exceed the available slack.
Using the slack representation~\eqref{eq:slackproj} and impacts from Section~\ref{sec:row}, this condition is immediate.

\begin{lemma}[Impact Threshold]\label{lem:impact}
The side $\le U$ of $\tilde\Gamma^{ij}_r$ restricts the box $[\ell_x,u_x]\times[\ell_y,u_y]$, that is, excludes at least one of its points, if and only if $d_i+d_j>C_U$.
Likewise, the side $\ge L$ restricts the box if and only if $d_i+d_j>C_L$.
\end{lemma}
\begin{proof}
In~\eqref{eq:slackproj}, the terms $a_ix-\underline{c}_i$ and $a_jy-\underline{c}_j$ vary independently over $[0,d_i]$ and $[0,d_j]$.
Their maximum sum over the box is $d_i+d_j$, so the side $\le C_U$ excludes a point, namely the vertex attaining this maximum, if and only if $d_i+d_j>C_U$.
The side $\ge L$ is symmetric.\qed
\end{proof}

For a binary anchor, $d_i=|a_i|$, so the condition $d_i+d_j>C$ with $C\in\{C_U,C_L\}$ becomes $|a_i|>C-d_j$, which yields the following ordering result.

\begin{corollary}[Prefix Property]\label{cor:prefix}
For every partner and every side, the binary anchors that satisfy the condition of Lemma~\ref{lem:impact} form a prefix of the binary variables of the constraint sorted by decreasing $|a_i|$.
\end{corollary}

Corollary~\ref{cor:prefix} motivates restricting the anchors of a constraint to the $K$ binary variables with the largest coefficient magnitudes $|a_i|$, which are the most restrictive anchors for every partner simultaneously.
With this choice, a constraint with $n$ terms, of which $b$ are binary, requires $O(n+b\log b+Kn)$ operations for its activities, anchor selection and pair arithmetic, in addition to queries to the implication graph and the clique table.
Furthermore, when an anchor $x=z_i$ is fixed to $v\in\{0,1\}$, existing relations in SCIP can tighten the bounds of other constraint variables $z_k$ ($k\ne i,j$), strengthening the residual activity bounds $[\minact^*_{-ij},\maxact^*_{-ij}]$ and tightening the closed-form intervals~\eqref{eq:closedform}. Once the constraint restricts the pair, the partner's own bounds implied by $x=v$ are also intersected into $[\lo^r_v,\up^r_v]$; if the bounds implied by $x=v$ are inconsistent, the interval is empty and the anchor is fixed to $1-v$.

\paragraph{Work filters.}
Lemma~\ref{lem:impact} also yields two tests that omit computations of the scan.
The \emph{constraint filter} omits a constraint if its two largest impacts do not exceed either slack, and the \emph{pair filter} omits a pair if $d_i+d_j$ exceeds neither slack.
The omitted single-constraint projections coincide with the box of the pair, so both filters are exact for the box projection.
Relations of an anchor can still restrict a pair that either filter omits, so the constraint filter applies only if no selected anchor has relations, and the pair filter omits only the box projection of a pair, while the conditioned projection is still computed.

\subsection{Scores for Light Probing}\label{sec:deduction}

The deduction phase processes the stored pairs sequentially.

For a variable $x$, let $\lambda^-_x$ and $\lambda^+_x$ be its numbers of down- and up-\emph{locks}, that is, of constraints that may become violated when only $x$ is decreased or increased~\cite{achterberg2007constraint}.
SCIP's standard probing processes the binary variables in decreasing order of the score
\[
  s_x=-\max\{\lambda^-_x,\lambda^+_x\}+10\min\{\iota^0_x,\iota^1_x\}+100\min\{|\kappa(x^0)|,|\kappa(x^1)|\}-M\,p_x-\xi_x,
\]
where $\iota^v_x$ counts the implications of the literal $x^v$, $\kappa(x^v)$ is the set of stored cliques containing $x^v$, $p_x$ counts earlier probes of~$x$ on both values, $M=\max\{-1,\max_{x'}\hat\sigma_{x'}\}$ is the largest structural score $\hat\sigma_{x'}$ (the first three terms), and $\xi_x\in[0,\frac12)$ is a random tie-breaker.
Thus, binary variables with few locks and many implications and cliques in both directions come first, and earlier probes are penalized; since $M$ is the largest score rather than the range of the scores, this penalty need not dominate the structural terms.

This score ranks single binary variables, whereas the deduction phase processes pairs, and its termination rule below counts pairs.
With the anchor-only score $s_x$, all partners of an anchor would receive the same score, so their order would be decided by the tie-breaker alone, while the history $p_x$ of the anchor would be charged once for each of its pairs.
We therefore score both endpoints of a pair and charge the history of both.
Let $h_x$ be the number of pairs containing the variable $x$ that were processed in earlier deduction phases.
A pair $(x,y)$ receives the score
\[
  s_{xy}=\sigma_x+\sigma_y-M\,(h_x+h_y)-\xi_{xy},
\]
where $\sigma_x=\min\{\lambda^-_x,\lambda^+_x\}-\lvert\lambda^-_x-\lambda^+_x\rvert=2\min\{\lambda^-_x,\lambda^+_x\}-\max\{\lambda^-_x,\lambda^+_x\}$, $M=2\max|\sigma_x+\sigma_y|+1$ exceeds the range of $\sigma_x+\sigma_y$ over the stored pairs, unlike in $s_x$, and $\xi_{xy}\in[0,\frac12)$ is a random tie-breaker.
The pairs are read in decreasing order of $s_{xy}$, that is, pairs whose endpoints were read least often come first, and among these, pairs whose endpoints are locked heavily and evenly in both directions.

The deduction phase terminates as soon as $\tau_1$ consecutive pairs yield no fixing (\ref{red:D1}) or aggregation (\ref{red:D3}), or $\tau_2$ consecutive pairs yield no reduction at all (\ref{red:D1}--\ref{red:D4}), that is, once it stops paying off; standard probing uses the same rule with 1000 and 50 consecutive probes, and both keep their counters across rounds.

\subsection{Post-filtering for Deductions}\label{sec:filters}

\emph{Publication filters} determine which of the conditional relations derived in the deduction phase are stored in SCIP; they never suppress an unconditional reduction (\ref{red:D1}--\ref{red:D3}) and trade the strength of the stored relations for space. Union bounds (\ref{red:D2}) are applied only if they move the bound by more than $\frac12$ for integral partners or pass the bound-improvement test of~\ref{flt:I1} for continuous ones.
Conflicts and implications occupy space in the clique table and the implication graph, which may store them already, and constraint propagators often derive them.
We therefore publish them selectively.
A conflict $\{x^v,y^w\}$ excludes the state $(x,y)=(v,w)$, or equivalently states the implications $x^v\Rightarrow y^{1-w}$ and $y^w\Rightarrow x^{1-v}$.

By Lemma~\ref{lem:impact}, a side of a single constraint excludes the state in which both binary variables take the values that maximize their terms in~\eqref{eq:slackproj} if and only if $d_i+d_j$ exceeds the slack of the side.
If all binary variables of a side pairwise conflict, they form a clique, which the constraint handlers of SCIP already extract~\cite{achterberg2007constraint,atamturk2000conflict}.
New conflicts thus come from sides whose conflict graph is neither empty nor complete, and from combinations of several constraints with stored relations.
A conflict $\{x^v,y^w\}$ is published unless one of the following holds:
\begin{enumerate}[label=(C\arabic*)]
  \item\label{flt:C1} it is already contained in a stored clique;
  \item\label{flt:C2} a single constraint that SCIP propagates (not all constraints are propagated) already derives the same conflict, and both $x^v$ and $y^{1-w}$ (or both $y^w$ and $x^{1-v}$) already belong to stored cliques.
\end{enumerate}
Filter~\ref{flt:C2} is a design choice without counterpart in standard probing, which publishes such conflicts: the propagator of that constraint already derives the implication ($x^v\Rightarrow y^{1-w}$ or $y^w\Rightarrow x^{1-v}$) at every search node, and both of its literals already lie in stored cliques, so publishing the conflict would only repeat in the clique table an implication that SCIP already derives through the constraint.

An implication $x^v\Rightarrow y\ge\beta$ on a general partner $y$ with unconditional bounds $[\ell_y,u_y]$ is published only if
\begin{enumerate}[label=(I\arabic*)]
  \item\label{flt:I1} $\beta=u_y$ or $\beta>\ell_y+\frac12$, as in SCIP's probing, and SCIP's bound-improvement test accepts $\beta$: $\beta-\ell_y$ exceeds $5\%$ of $\min\{u_y-\ell_y,|\ell_y|\}$, or $\ell_y<0\le\beta$;
  \item\label{flt:I2} no stored implication $x^v\Rightarrow y\ge\beta'$ with $\beta'\ge\beta$ exists.
\end{enumerate}
Upper-bound implications are filtered symmetrically.
Finally, following SCIP's standard probing convention, conflicts and implications are published for an anchor $x$ only if $\lambda^-_x>0$ and $\lambda^+_x>0$, as singly locked variables are candidates for dual fixing presolving, which fixes such a variable to the bound in its unlocked direction and makes its relations obsolete.

\section{Computational Results}\label{sec:experiments}

We implement light probing as a presolver on a development branch of SCIP~\cite{hojny2025scipoptimizationsuite100} and use SoPlex~9.0.0 as the LP solver.

\paragraph{Setup and data.}
We evaluate all four combinations of standard and light probing.
Configuration \texttt{none} disables both techniques, and \texttt{light} enables light probing alone.
The SCIP default in this experiment, \texttt{probing}, uses standard probing alone. Our development branch enables both techniques by default (\texttt{both}).
We use default values for all other parameters.
SCIP's standard development benchmark comprises 328 instances from MIPLIB~2017~\cite{gleixner2021miplib}, MIPLIB~2010~\cite{koch2011miplib}, COR@L~\cite{coral2010instances} and earlier MIPLIB editions.
We use seed shifts 0--2, which shift all random seeds of SCIP's plugins and the LP solver, giving 984 runs per configuration.
Each run uses one thread on an exclusive cluster node with Intel Xeon Gold 6338 CPUs and a time limit of $7200$\,s.
We report shifted geometric means (SGM), with a shift of 1\,s for solving time and 100 for node counts. Node counts include restarts.
A pair of runs on the same instance and seed is \emph{affected} if at least one run solves the instance and the runs differ in dual LP iterations or total nodes.

\subsection{Sensitivity to Light Probing Parameters}\label{sec:sensitivity}

Table~\ref{tab:params} lists the numerical parameters of light probing and their default values.

\begin{table}[ht]
\centering\small
\caption{Numerical parameters of the light probing presolver and their default values.}\label{tab:params}
\begin{tabular*}{\linewidth}{@{\extracolsep{\fill}}llll@{}}
\toprule
Parameter & Symbol & Default & Meaning\\
\midrule
\texttt{maxanchors} & $K$ & $4$ & anchors per constraint\\
\texttt{maxuseless} & $\tau_1$ & $4000$ & pairs without fixing or aggregation\\
\texttt{maxtotaluseless} & $\tau_2$ & $200$ & pairs without any reduction\\
\texttt{maxpairs} & $N_{\max}$ & $500\,000$ & absolute capacity of the pair store\\
\texttt{maxpairsfactor} & $\rho$ & $4$ & capacity of the pair store per variable\\
\bottomrule
\end{tabular*}
\end{table}

We study the Table~\ref{tab:params} parameters in presolve-only runs on our benchmark.
We test $K\in\{1,2,4,8,16\}$ and halve or double each other limit individually.

\begin{table}[htbp]
\centering\small
\caption{Sensitivity to the anchor limit with the other parameters at their defaults. Time share is the fraction of total presolving time spent in light probing across the 328 instances. More and fewer count instances relative to the default setting. Model reductions count fixings, aggregations, and bound changes. Graph deductions count cliques and implications.}\label{tab:anchor-sensitivity}
\begin{tabular*}{\linewidth}{@{\extracolsep{\fill}}lrrrrr@{}}
\toprule
& & \multicolumn{2}{c}{Model reductions} & \multicolumn{2}{c}{Graph deductions}\\
\cmidrule(lr){3-4}\cmidrule(l){5-6}
Setting & Time share (\%) & More & Fewer & More & Fewer\\
\midrule
$K=1$ & 2.1 & 23 & 25 & 33 & 88\\
$K=2$ & 3.0 & 14 & 27 & 32 & 79\\
$K=4$ (default) & 4.0 & -- & -- & -- & --\\
$K=8$ & 5.4 & 15 & 17 & 67 & 31\\
$K=16$ & 7.3 & 16 & 17 & 65 & 35\\
\bottomrule
\end{tabular*}
\end{table}

At the defaults, light probing accounts for 4.0\% of the total presolving time (Table~\ref{tab:anchor-sensitivity}). Reducing $K$ from 4 to 1 roughly halves this share, and raising $K$ to 8 or 16 increases it to 5.4\% and 7.3\%, respectively. Raising $K$ above its default increases and decreases model reductions on similar numbers of instances, which confirms that the prefix of Corollary~\ref{cor:prefix} captures the restricting anchors, whereas graph deductions decrease on 88 instances and increase on 33 at $K=1$, and the counts reverse for $K\ge8$.

For the other parameters, doubling the per-variable budget $\rho$ reduces the number of instances with a full store from 118 to 81 and raises light probing time by 29\%. Doubling $\tau_1$ and $\tau_2$ individually increases graph deductions on 46 and 43 instances, respectively. Across the tested deduction phase limits, summed light probing time stays within 2\% of the default.
With larger storage budgets and higher deduction phase limits, light probing accounts for 8.4\% of presolving time at $K=8$ and 12.2\% at $K=16$, with smaller presolved problems on 22 and 26 instances, respectively.

\suppressfloats[t]
\subsection{Overall Performance}\label{sec:overall}

Without standard probing, enabling light probing reduces SGM solving time by 6.8\% and solves four additional runs (Table~\ref{tab:ablation}).
With standard probing enabled, the time saving is 2.6\%, with one fewer run solved.
On the 844 instance-seed pairs solved by all four settings, the corresponding time savings are 4.4\% and 3.1\%.

\begin{table}[htbp]
\centering\small
\caption{Solving performance of the four probing configurations. Each panel compares the settings on the same instance-seed pairs, with ratios relative to \texttt{probing}.}\label{tab:ablation}
\begin{tabular*}{\linewidth}{@{\extracolsep{\fill}}lrrrrr@{}}
\toprule
Configuration & Solved & Time (s) & Time ratio & Nodes & Node ratio\\
\midrule
\multicolumn{6}{@{}c@{}}{\emph{All 984 instance-seed pairs}}\\
\cmidrule{1-6}
\texttt{none} & 871 & 283.9 & 1.129 & 2\,784 & 1.136\\
\texttt{light} & 875 & 264.7 & 1.052 & 2\,547 & 1.039\\
\texttt{probing} (default) & 886 & 251.5 & 1.000 & 2\,451 & 1.000\\
\texttt{both} & 885 & 244.9 & \textbf{0.974} & 2\,353 & \textbf{0.960}\\
\midrule
\multicolumn{6}{@{}c@{}}{\emph{844 instance-seed pairs solved by all four settings}}\\
\cmidrule{1-6}
\texttt{none} & 844 & 169.5 & 1.093 & 2\,154 & 1.124\\
\texttt{light} & 844 & 162.1 & 1.045 & 2\,011 & 1.049\\
\texttt{probing} (default) & 844 & 155.1 & 1.000 & 1\,917 & 1.000\\
\texttt{both} & 844 & 150.3 & \textbf{0.969} & 1\,844 & \textbf{0.962}\\
\bottomrule
\end{tabular*}
\end{table}

Light probing runs before standard probing in each presolving round.
It acts on standard probing in two ways: its reductions enter the model before standard probing probes, and they shift the points at which standard probing stops and reruns, since a variable it fixed is skipped and a probe whose deductions it has already applied counts toward the stopping limit for probes without deductions.
With light probing enabled, standard probing performs 35\% fewer fixings and 39\% fewer aggregations in 30\% fewer calls. Across all presolvers, the totals for fixings, aggregations, and bound changes each differ by at most 0.7\%.
Light probing takes a median of 0.06\,s per run.

Much of the time saving when both techniques run together comes from the five \texttt{drayage} instances.
On the remaining 969 runs, light probing saves 5.3\% with standard probing disabled and 0.4\% with it enabled.
There, the stops and reruns of standard probing dominate: the runs with fewer standard probing calls are clearly faster, whereas the runs with additional standard probing calls or presolving rounds, triggered by the bound changes of light probing, are slightly slower.
The reductions that light probing adds to the model matter less: the runs on which \texttt{both} leaves fewer variables are only slightly faster, whereas the runs on which it leaves more, which points to an earlier stop of standard probing, are substantially faster.
We analyze the \texttt{drayage} instances in the next section.

\suppressfloats[t]
\subsection{The Drayage Instances}\label{sec:drayage}

On all five \texttt{drayage} instances, adding light probing to standard probing leaves the first LP bound, the root LP value after presolving and before cuts, unchanged.
The mean number of variables remaining after presolving rises from 5588 to 6955, and the SGM node count falls from 836 to 84 (Table~\ref{tab:drayage}).
SGM solving time falls from 48.7\,s to 10.8\,s. The exception is \texttt{drayage-25-27}, on which the two configurations take about the same time.

\begin{table}[htbp]
\centering\footnotesize\setlength{\tabcolsep}{4pt}
\caption{Solving times and node counts for the \texttt{drayage} instances over three seeds.}\label{tab:drayage}
\begin{tabular*}{\linewidth}{@{\extracolsep{\fill}}lrrrr@{\qquad}rrrr@{}}
\toprule
 & \multicolumn{4}{c}{Time (s)} & \multicolumn{4}{c}{Nodes}\\
\cmidrule(lr){2-5}\cmidrule(lr){6-9}
instance & \texttt{none} & \texttt{light} & \texttt{probing} & \texttt{both} & \texttt{none} & \texttt{light} & \texttt{probing} & \texttt{both}\\
\midrule
\texttt{drayage-25-23} & 136.5 & 36.5 & 45.4 & 5.9 & 1116 & 4 & 874 & 2\\
\texttt{drayage-25-27} & 222.3 & 113.1 & 85.3 & 85.2 & 2731 & 1148 & 2620 & 1860\\
\texttt{drayage-25-32} & 345.2 & 49.9 & 73.2 & 6.7 & 4253 & 2 & 1437 & 1\\
\texttt{drayage-100-12} & 152.5 & 85.3 & 68.5 & 10.5 & 1431 & 1071 & 1649 & 3\\
\texttt{drayage-100-23} & 84.7 & 36.0 & 13.7 & 3.3 & 115 & 2 & 1 & 1\\
\midrule
all 15 runs & 168.5 & 57.7 & 48.7 & 10.8 & 1276 & 175 & 836 & 84\\
\bottomrule
\end{tabular*}
\end{table}

With standard probing disabled, the light probing presolver fixes 869--1596 variables per run in at most 0.25\,s.
Compared with \texttt{none}, the SGM node count falls from 1276 to 175 and SGM solving time falls from 168.5\,s to 57.7\,s.

Standard probing alone repeatedly reaches SCIP's limit of 25 variable deletions per call and resumes in the next presolving round. It takes 88--93 calls per run.
When light probing runs first, it fixes 1463--1911 variables. Standard probing soon encounters 50 consecutive probes without a deduction and stops after only 9--14 calls in total.
Mean presolving time falls by 10.3\,s per run.

The search trees motivated the examination of symmetry propagation inside probing. To break symmetries, SCIP especially adds orbitope constraints whose propagation callbacks also run during probing.
Standard probing applies the deductions of its probes to the model, so alone it turns the symmetry consequences of the orbitopes into the fixings that fill its calls round after round.
These fixings are symmetry choices, and the search varies widely across seeds, whereas the variability appears to decrease with light probing, as it terminates standard probing earlier.
Standard probing alone fixes the most variables yet searches larger trees than light probing alone (Table~\ref{tab:drayage}), since the additional fixings cost presolving time without reducing the search.
This observation led to a separate experiment on which constraints SCIP propagates in probing mode.

\suppressfloats[t]
\subsection{Restricting Propagation in Probing Mode}\label{sec:restriction}

SCIP uses probing mode, a temporary dive whose local bound changes are undone afterwards, for standard probing, strong branching with domain propagation, and diving heuristics.
A change to SCIP master (commit \texttt{d634df5f0c}) restricts propagation in this mode to enforced or conflict constraints, since a constraint that is not enforced is redundant for the model by convention, while conflict constraints are generated, also during probing, to prune subtrees early. In particular, this excludes orbitope constraints from probing.
We evaluate this change by comparing SCIP before and after it on the same instances and seeds (Table~\ref{tab:restriction}).

\begin{table}[htbp]
\centering\small\setlength{\tabcolsep}{4pt}
\caption{Effect of restricting propagation in SCIP's probing mode. Time and node ratios are relative to SCIP before the change in each subset.}\label{tab:restriction}
\begin{tabular*}{\linewidth}{@{\extracolsep{\fill}}llrrrrr@{}}
\toprule
Subset (runs) & Build & Solved & Time (s) & Time ratio & Nodes & Node ratio\\
\midrule
All (984) & default & 886 & 252.2 & 1.000 & 2\,450 & 1.000\\
& restricted & 891 & 243.9 & \textbf{0.967} & 2\,385 & \textbf{0.974}\\
\midrule
Without \texttt{drayage} (969) & default & 871 & 258.6 & 1.000 & 2\,490 & \textbf{1.000}\\
& restricted & 876 & 256.6 & \textbf{0.992} & 2\,493 & 1.001\\
\midrule
\texttt{drayage} only (15) & default & 15 & 49.0 & 1.000 & 836 & 1.000\\
& restricted & 15 & 8.4 & \textbf{0.171} & 59 & \textbf{0.070}\\
\bottomrule
\end{tabular*}
\end{table}

The restriction reduces SGM solving time by 3.3\% across the benchmark and by 3.7\% on the 870 instance-seed pairs solved both before and after the change.
Outside the \texttt{drayage} family, the time saving is 0.8\%.
For the 72 pairs outside this family where SCIP propagates orbitope constraints before the change, SGM solving time falls by 2.2\% and the SGM node count rises by 11.0\%.

On \texttt{drayage}, mean presolving time falls from 12.3\,s to 3.6\,s.
The restriction also acts directly on strong branching, which runs in probing mode as well: its time per node falls from 3.6\,ms to 0.4\,ms.
The number of runs that finish without branching rises from 4 to 11 out of 15.

\section{Conclusion}

This paper studied probing in mixed-integer programming through a projection view in which every deduction on a variable pair follows from two intervals enclosing the projection of the feasible set onto that pair (Section~\ref{sec:fibers}).
At its single-constraint extreme, light probing computes these intervals in closed form per linear constraint and intersects them over the constraints containing the pair (Section~\ref{sec:row}), made practical by an impact threshold, whose prefix property guides the anchor selection, a lock-based pair score, and publication filters (Section~\ref{sec:scan}).

Light probing alone recovers part of the benefit of standard probing at a small share of presolving time (Section~\ref{sec:experiments}); added to standard probing, it finds a share of the fixings and aggregations first while the total reductions of all presolvers barely change, so that standard probing stops earlier.
Outside the \texttt{drayage} family, avoided and additional probing work largely balance, and the gain follows the earlier stop of standard probing rather than the reductions light probing adds to the model.
On \texttt{drayage}, the earlier stop of standard probing leaves more variables yet much smaller search trees, which exposed that its probes propagated the symmetry handling constraints; the resulting restriction of probing now applies in SCIP by default.

Beyond this presolver, the projection view is a building block for research on probing: the deductions are described by two intervals alone, and intervals from different sources combine naturally by intersection, so that single-constraint projections, propagation over a bounded number of constraints, and full domain propagation can be compared generically by the tightness of their intervals, to be balanced with respect to their computational efforts.
Combining interval sources also raises the question of how the deductions of one should steer the termination of the other, since here the termination, not the tightness, decided the gain.
Further directions refine the selection of constraints and anchors and extend light probing to combinatorial anchors, such as the assignments of a set of binary variables, especially one given by a clique, commonly known as clique probing.

\bibliographystyle{splncs04}
\bibliography{refs}

\end{document}